\documentclass[12pt,reqno]{amsart}
\usepackage{microtype}
\usepackage{a4wide}
\usepackage{preamble}
\usepackage{float}
\DeclareMathOperator{\sgn}{sgn}

\title{Uniqueness of the Tangent Cone $C_{3,3}\times\R^k$}
\author[Lihn]{Zachary Lihn}
\address{Department of Mathematics, Princeton University, Princeton, NJ, USA}
\email{zl3140@princeton.edu}

\begin{document}
\begin{abstract}
    We prove uniqueness of the multiplicity-one cylindrical tangent cones $C_{3,3}\times\R^k$ for any $k\geq1$, where $C_{3,3}$ is the Simons cone. This extends a theorem of Sz\'ekelyhidi for $k=1$, and gives a new proof in that case.
\end{abstract}
\maketitle

\section{Introduction}\label{sec:intro}

Let $C_{3,3}=\{(X,Z)\in\R^4\times\R^4:\ |X|=|Z|\}$ be the Simons cone, and for $k\geq1$ let $\mb C=C_{3,3}\times\R^k\subset\R^{8+k}$. In this note we prove the following theorem:

\begin{thm}\label{thm:main}
  Let $V$ be a stationary integral $(7+k)$-varifold in an open subset of $\R^{8+k}$ containing $0$ and let $k\geq 1$. If some tangent cone of $V$ at $0$ is a rotation of $\mb C = C_{3,3}\times \R^k$ with multiplicity one, then it is the unique tangent cone of $V$ at $0$.
\end{thm}

Uniqueness of tangent cones is a basic and important question in the study of minimal surfaces, see for instance \cite{AllardAlmgren1981Radial,Simon1983Asymptotics} for classical work in the case of isolated singularities. For cylindrical cones of the form $C\times\R^k$ with $k\geq1$, the work of \cite{Simon1993CylindricalTangentCones,Simon1994CylindricalUniqueness} proved uniqueness of  cylindrical tangent cones under varying hypotheses of \emph{integrability}--roughly, a condition guaranteeing that all degree 1 homogeneous Jacobi fields on $C\times \R^k$ come from ambient rotations of the cone. 

For the cylinder $\mb C =C_{3,3}\times \R^k$ over the Simons cone the integrability condition fails (see Section~\ref{ss:jacobi}). Nevertheless, the breakthrough work of \cite{Szekelyhidi2026Uniqueness} proves uniqueness of tangent cones of the form $C_{3,3}\times \R$ (the case $k=1$ of Theorem~\ref{thm:main}) through a careful construction of comparison surfaces to establish a  \L ojasiewicz--Simon inequality (see also \cite{FiresterTsiamisWang2026Uniqueness} for an adaptation of the method to the cone $C_{2,4}\times\R$). However, the construction of comparison surfaces in \cite{Szekelyhidi2026Uniqueness} appears to be  more difficult when $k>1$ due to the fact that the link of $C_{3,3}\times \R^k$ has nonisolated singular set \cite[Remark 7.7]{Szekelyhidi2026Uniqueness}. Thus, the proof of Theorem~\ref{thm:main} gives an alternate approach to establishing the  \L ojasiewicz--Simon inequality for all $k\geq 1$ which bypasses the comparison surfaces completely and  is reduced to a single computation (Proposition~\ref{prop:radial-tilt}). Nonetheless, we follow the general approach of \cite{Szekelyhidi2026Uniqueness} in proving a \L ojasiewicz--Simon inequality, as well as the ideas of \cite{EdelenSpolaor2023QuadraticCones,EdelenSzekelyhidi2024Liouville,Szekelyhidi2026Uniqueness,Szekelyhidi2026MinimalHypersurfaces,Szekelyhidi2023Survey} for the nonconcentration estimates c.f. Proposition~\ref{prop:es}.

During the proof we will also observe that $\mb C$ is not integrable, and is  isolated among cones modulo rotations. For $k=1$ this was shown in \cite[Proposition~6.5]{Szekelyhidi2026Uniqueness}.

\begin{thm}\label{thm:isolated-intro}
  There is a neighborhood of $\mb C$ in the varifold topology in which every stationary integral cone is $Q_\#\mb C$ for some $Q\in O(8+k)$.
\end{thm}

For further work on minimal hypersurfaces with cylindrical tangent cones we mention also the recent works  \cite{Simon2023PrescribedSingularSet, Liu2026FractalSingularSets, MazzeoParker2026Nonproduct, HalavatiSpolaor2026Analyticity, HalavatiSpolaor2026CylindricalSingularities}.

\subsection*{Outline of the proof}
We follow the general scheme of \cite{Szekelyhidi2026Uniqueness} to establish a \L ojasiewicz--Simon  type inequality. Setting 
\begin{equation*}
  e_j :=\Bigl(\int_{B_{2^{-j}}\setminus B_{2^{-j-1}}}\frac{|z^\perp|^2}{|z|^{n+2}}\,d\|V\|(z)\Bigr)^{1/2},
\end{equation*}
it is well-known (c.f. \cite{AllardAlmgren1981Radial,Simon1983Asymptotics}) that the summability $\sum_{j=1}^\infty e_j <+\infty$ implies that the tangent cone is unique. To establish this summability it will be convenient, as in \cite{Szekelyhidi2026Uniqueness,EdelenSzekelyhidi2024Liouville}, to measure the distance from $V$ to a rotation of $\mb C$ by means of the Hardt--Simon foliation of $\R^8\setminus C_{3,3}$. Letting $\delta_j$ be the distance to the closest rotation of $\mb C$ at a given dyadic scale $2^{-j}$, we observe that the following dichotomy holds: either $\delta_j$ has decayed relative to an adjacent scale, e.g. $\delta_j\leq \max\{\frac{1}{2}\delta_{j-1}, \frac{1}{2}\delta_{j+1}\}$; or it is comparable to its adjacent scales. The former case is easier and may be   handled either  by a suitable three annulus lemma or a  summation trick using envelopes of the $\delta_j$, see  Lemma~\ref{lem:summation}. 

In the latter case, $V$ has neither decayed nor grown on smaller or larger scales, and thus one can show that at such a scale it is modeled on a homogeneous degree 1 Jacobi field. If $\mb C$ were integrable, all such Jacobi fields would simply come from ambient rotations and one could remove them to obtain decay. However, an alternate argument is needed to treat nonintegrable Jacobi fields. The main estimate of this paper, Proposition~\ref{prop:radial-tilt}, shows that in this latter situation  we have the estimate
\begin{equation}\label{eq:intro-radial-tilt}
  e_j \geq c \delta_j^{4/3}.
\end{equation}
Similar estimates were obtained in \cite[\S6]{Szekelyhidi2026Uniqueness} when $k=1$. We next describe how our proof allows to extend to all $k\geq 1$.

The proof of Proposition~\ref{prop:radial-tilt} and hence (\ref{eq:intro-radial-tilt}) will be by a contradiction and blowup argument. After possibly rotating, we may assume that a putative contradiction sequence is modeled on one of the nonintegrable degree 1 homogeneous Jacobi fields $U_P = r^{-2}P(y)-\frac16\Delta_yP(y)$, where $P$ is a cubic polynomial on $\R^k$. Applying the nonconcentration estimate of \cite{EdelenSzekelyhidi2024Liouville}, we see that $P\neq 0$. Applying the nonconcentration estimate again, we show that at scale $\sim \delta^{1/3}$ (the scale where the graphical description of the varifolds breaks down), the varifold is close to the leaf of the foliation with parameter $\delta P(y)$ over a point $y$ of the spine (Lemma~\ref{lem:blowup-limits}).

As in \cite{Szekelyhidi2026Uniqueness}, to obtain a contradiction it will be necessary to obtain ``second order'' information derived from the second coefficient of the graph for the Hardt-Simon foliation. More precisely, we write the leaf with parameter $\lam$ as a graph over $C_{3,3}$ of a function $h_\lam(r) = \lam r^{-2}+b\,\lam|\lam|^{1/3}r^{-3}+\cdots$, where $b\neq0$ by \cite{Szekelyhidi2026Uniqueness}. While the nonconcentration estimate implies $V$ is close to the foliation leaf with parameter $\delta P(y)$, the leading term of $U_P$ agrees with the first term of $h_{\delta P(y)}$ and thus we must obtain an obstruction through  the higher order terms, namely the coefficient $b\neq 0$. While in \cite{Szekelyhidi2026Uniqueness} this is done through constructing comparison surfaces, it is at this point that we depart from \cite{Szekelyhidi2026Uniqueness} and where the main contribution of the paper lies. 

The main observation is that if $u$ is the graphing function for $V$ and we set $v=\delta^{-1}r^2 u$, then at distance $r\approx\delta^{1/3}$ we know $v\approx r^{-2}\delta^{-1} h_{\delta P(y)} = P(y) + b\delta^{1/3}P(y) | P(y)|^{1/3}\frac{1}{r}$. On the other hand, since $u$ almost solves the Jacobi equation over $\mb C$, one can show that $v$ is approximately a harmonic function on $\R^3\times \R^k$ away from the spine. Since $r^{-1}$ is the fundamental solution of the Laplacian on $\R^3$, we see that roughly speaking $\Delta v \approx b\delta^{1/3}P|P|^{1/3} \cH^k\mres_{\{0\}\times \R^k}$ as distributions. On the other hand $r^2U_P$ is harmonic and so letting $\chi$ be a cutoff in $\rho$ we obtain
\begin{equation}\label{eq:intro-green}
\int \chi r^2 U_P \Delta v = -\int \chi'\left( r^2 U_P \partial_\rho v - v\partial_\rho (r^2 U_P)\right).
\end{equation}
By the considerations before, the left hand side is nonzero. However, since $r^2U_P$ is homogeneous the integrand in the right hand side is $\approx \chi'  \rho^{-1} (u-\rho \partial_\rho u)$, which one can show is estimated by the quantity $e_j$. In reality one takes a specific variation to obtain (\ref{eq:intro-green}) and integrates over the domain obtained by removing a tube around the spine. Moreover, one must show that nonlinear errors from  the minimal surface equation are small.

The paper is organized as follows. In Section~\ref{sec:prelim} we collect the facts about the Simons cone, its Hardt--Simon foliation and the Jacobi fields of $\mb C$ which we need, together with the non-concentration estimate. In Section~\ref{sec:tilt} we prove Proposition~\ref{prop:radial-tilt} and Theorem~\ref{thm:isolated-intro}. In Section~\ref{sec:uniqueness} we prove Theorem~\ref{thm:main}.

\begin{rmk}
  With small modifications the proof extends to other nonintegrable cylindrical cones such as the cone $C_{2,4}\times \R^k$ considered by \cite{FiresterTsiamisWang2026Uniqueness}. We note also that the ideas in this paper can be modified to obtain uniqueness for the cylindrical quadratic cone $C_{1,5}\times \R^k$, which is only minimizing on one side. Uniqueness of other cylindrical cones are also well within reach of current AI capabilities. 
\end{rmk}

\subsection*{Acknowledgements}
This proof of uniqueness was found by GPT-Astra 6.2. The author worked to understand, simplify, and rewrite the proof in a more understandable way. AI tools were also used during the writing of the article.

This material is based upon work supported by the National Science Foundation Graduate
Research Fellowship Program under Grant No. DGE-2444107. Any opinions, findings, and
conclusions or recommendations expressed in this material are those of the author(s) and
do not necessarily reflect the views of the National Science Foundation.

\section{Preliminaries}\label{sec:prelim}

We collect here the facts about the Simons cone, its Hardt--Simon foliation and the Jacobi fields of $\mb C$ which we need for the proof. We refer to \cite{HardtSimon1985Isolated,Szekelyhidi2026Uniqueness,EdelenSzekelyhidi2024Liouville} for more details.

\subsection{The Simons cone and foliation}\label{ss:leaves}

Fix $k\geq1$ and put $n=7+k$. We write $z=(X,Z,y)\in\R^4\times\R^4\times\R^k$ for the points of $\R^{n+1}$,  $x=(X,Z)$, $r=|x|$, $\rho=|z|$ and $\pi_x(z)=x$. Let
\begin{equation*}
  C_{3,3}=\{|X|=|Z|\}\subset\R^8,\qquad \mb C=C_{3,3}\times\R^k\subset\R^{n+1} .
\end{equation*}
Denote by $\Theta_{\mb C}=\ome_n^{-1}\|\mb C\|(B_1)$ the density at the origin.  Let $\Sigma=C_{3,3}\cap S^7$ be the link of the Simons cone and let
\begin{equation*}
  E_+=\{|Z|<|X|\},\qquad E_-=\{|Z|>|X|\}
\end{equation*}
be the two components of $\R^8\setminus C_{3,3}$. The unit normal of $C_{3,3}\setminus\{0\}$ pointing into $E_+$ is $\nu_{C_{3,3}}(x)=|x|^{-1}(X,-Z)$. On $\reg\mb C$ we put $\nu_{\mb C}(x,y)=(\nu_{C_{3,3}}(x),0)$ and, for a function $u$ on a subset of $\reg\mb C$,
\begin{equation*}
  \graph_{\mb C}(u)=\{z+u(z)\nu_{\mb C}(z)\},
\end{equation*}
so that positive values of $u$ point into $E_+$. For $s>0$ let $\eta_{0,s}(z)=s^{-1}z$, and for a varifold $V$ let $V_s=(\eta_{0,s})_\#V$. Finally, for $0<a<b$ let $A_{a,b}=\{a<|z|<b\}$. Throughout, $C$ and $c$ denote positive constants which may change from line to line, and which depend only on $k$ unless stated otherwise.

The following contains the main properties of the Hardt--Simon foliation associated to $C_{3,3}$ which we will need. As in \cite{Szekelyhidi2026Uniqueness}, a crucial ingredient in the proof will be the higher-order expansion for the function $h(r)$ defining the foliation, and the fact (derived in \cite{Szekelyhidi2026Uniqueness}) that its second coefficient $b$ is nonzero.
\begin{prop}[\cite{BombieriDeGiorgiGiusti1969MinimalCones}, \cite{HardtSimon1985Isolated}, {\cite[Proposition~3.3]{Szekelyhidi2026Uniqueness}}]\label{prop:leaves}
  There are smooth embedded minimal hypersurfaces $H_\pm\subset E_\pm$, closed in $\R^8$ and invariant under $O(4)\times O(4)$, such that the following hold.
  \begin{enumerate}[label=\textup{(\roman*)}]
    \item $H_\pm$ is a radial graph over $E_\pm\cap S^7$, and $H_-$ is the image of $H_+$ under $(X,Z)\mapsto(Z,X)$.
    \item There is $b<0$ such that outside a compact set, $H_+$ is the graph over $C_{3,3}$ of a function $h(r)$ with
    \begin{equation*}
      h(r)=r^{-2}+b\,r^{-3}+O(r^{-5}),\qquad h'(r)=-2r^{-3}-3b\,r^{-4}+O(r^{-6}) .
    \end{equation*}
  \end{enumerate}
\end{prop}

For $\lam\neq0$ we define
\begin{equation*}
  H_\lam=|\lam|^{1/3}H_{\sgn\lam},\qquad T_\lam=H_\lam\times\R^k
\end{equation*}
and $H_0=C_{3,3}$, $T_0=\mb C$. Outside a compact set, $H_\lam$ is the graph over $C_{3,3}$ of $h_\lam(r)=\sgn(\lam)|\lam|^{1/3}h(|\lam|^{-1/3}r)$, and
\begin{equation}\label{eq:leaf-expansion}
  h_\lam(r)=\lam r^{-2}+b\,\lam|\lam|^{1/3}r^{-3}+O(\lam^2r^{-5}),\qquad h_\lam'(r)=-2\lam r^{-3}-3b\,\lam|\lam|^{1/3}r^{-4}+O(\lam^2r^{-6}) .
\end{equation}

Next we define the function $F:\R^8\to \R$   by 
\begin{equation*}
  F = \lam \quad \text{ on } H_{\lam},
\end{equation*}
i.e. it yields the parameter of the foliation. By abuse of notation we will also extend it trivially as a function of $z=(x,y) \in \R^{n+1}$, so that $T_\lam=\{F=\lam\}$.  We next collect the technical properties of $F$ we will need. In particular, part (ii) of the following lemma relates $F$ to the height $t$ over $C_{3,3}$: the point at height $t$ over $x$ lies on the part of its leaf which is a graph over the cone, and so $F$ is approximately $|x|^2t$ there.

\begin{lem}\label{lem:F}
  The  function $F$ is continuous on $\R^8$ and homogeneous of degree $3$. Moreover the following hold.
  \begin{enumerate}[label=\textup{(\roman*)}]
    \item $|F(x)-F(x')|\leq C(|x|+|x'|)^2\,|x-x'|$ for $x,x'\in\R^8$.
    \item There are $c>0$ and $C$ such that, for $x\in C_{3,3}\setminus\{0\}$ and $|t|\leq c|x|$, the number $\lam=F(x+t\nu_{C_{3,3}}(x))$ satisfies $t=h_\lam(|x|)$. Consequently
    \begin{equation}\label{eq:F-normal}
      \bigl|F(x+t\nu_{C_{3,3}}(x))-|x|^2t\bigr|\leq C\,|x|^{-1}\bigl(|x|^2|t|\bigr)^{4/3},
    \end{equation}
    and in particular $\frac12|x|^2|t|\leq|F(x+t\nu_{C_{3,3}}(x))|\leq2|x|^2|t|$.
  \end{enumerate}
\end{lem}

\begin{proof}
  Since $H_\pm$ are closed in $\R^8$ and do not meet $C_{3,3}$, Proposition~\ref{prop:leaves}(i) implies that $F$ is continuous, homogeneous of degree $3$, and smooth on $E_+\cup E_-$.

  We first prove (ii). Let $R_0$ be so large that $H_+$ is the graph of $h$ outside $B_{R_0}$, and that $|h(r)|\leq2r^{-2}\leq\frac12r$ there. Since $H_+\cap B_{R_0}$ is a bounded subset of $H_+$, its points $p$ satisfy $\dist(p,C_{3,3})\geq2c|p|$ for some $c>0$, and by scaling and symmetry the same holds for the points of $H_\lam\cap B_{R_0|\lam|^{1/3}}$ for every $\lam\neq0$. Now let $x\in C_{3,3}\setminus\{0\}$ and $0<|t|\leq c|x|$, and set $p=x+t\nu_{C_{3,3}}(x)$ and $\lam=F(p)$. Since $\dist(p,C_{3,3})\leq c|p|$, the point $p$ lies outside $B_{R_0|\lam|^{1/3}}$, and therefore $p=x'+h_\lam(|x'|)\nu_{C_{3,3}}(x')$ for some $x'\in C_{3,3}$. The map $(x',t)\mapsto x'+t\nu_{C_{3,3}}(x')$ is injective on $\{|t|<|x'|\}$, and thus $x'=x$ and $t=h_\lam(|x|)$. Since $|\lam|^{1/3}|x|^{-1}\leq2R_0^{-1}$, the expansion \eqref{eq:leaf-expansion} gives $t=\lam|x|^{-2}\bigl(1+O(|\lam|^{1/3}|x|^{-1})\bigr)$, which implies \eqref{eq:F-normal}.

  We now prove (i). Since $F$ is continuous and vanishes on $C_{3,3}$, it suffices to show that $|\nabla F|\leq C|\cdot|^2$ on $E_+\cup E_-$, and by homogeneity and compactness we only need to consider the points $x+t\nu_{C_{3,3}}(x)$ with $x\in C_{3,3}$ and $0<|t|\leq c|x|$. Here $F$ is a function $\lam(r,t)$ of $r=|x|$ and $t$, which by (ii) is determined by the equation $t=h_\lam(r)$. Differentiating the definition of $h_\lam$ and using Proposition~\ref{prop:leaves}(ii) we obtain, with $s=|\lam|^{-1/3}r\geq\frac12R_0$,
  \begin{equation*}
    \ptl_\lam h_\lam(r)=\tfrac13|\lam|^{-2/3}\bigl(h(s)-sh'(s)\bigr)=r^{-2}\bigl(1+O(s^{-1})\bigr)\geq\tfrac12r^{-2},
  \end{equation*}
  after enlarging $R_0$ once more, while $|h_\lam'(r)|\leq C|\lam|r^{-3}\leq C$. It follows from the implicit function theorem that $|\ptl_t\lam|+|\ptl_r\lam|\leq Cr^2$, as desired.
\end{proof}

\subsection{Distance to the cylinder and radial tilt}\label{ss:functionals}

For $Q\in O(n+1)$, a varifold $V$ and an open set $U$ we define, as in \cite{Szekelyhidi2026Uniqueness,EdelenSzekelyhidi2024Liouville},
\begin{equation}\label{eq:DQ}
  D_Q(V;U)=\sup_{z\in\spt\|V\|\cap U}|z|^{-3}\,|F(\pi_xQ^{-1}z)|,\qquad e(V;U)=\Bigl(\int_U\frac{|z^\perp|^2}{|z|^{n+2}}\,d\|V\|(z)\Bigr)^{1/2},
\end{equation}
where $z^\perp$ is the component of $z$ normal to $V$, and we write $D_I$ when $Q$ is the identity.

Fixing a metric inducing varifold convergence in $A_{1/4,4}$, we say that $V$ is \emph{$\eps$-close to $\mb C$} if the restrictions of $V$ and $\mb C$ to $A_{1/4,4}$ are at distance less than $\eps$. Throughout, $V$ and $V_j$ denote stationary integral $n$-varifolds in open sets containing $A_{1/4,4}$, and $V_j\to\mb C$ means convergence as varifolds in $A_{1/4,4}$.

\begin{lem}\label{lem:DQ-properties}
  Let $U$ be an annulus and $Q,Q'\in O(n+1)$.
  \begin{enumerate}[label=\textup{(\roman*)}]
    \item $|D_Q(V;U)-D_{Q'}(V;U)|\leq C\|Q-Q'\|$ for every varifold $V$.
    \item Let $G\subset O(n+1)$ be the group of rotations which preserve $\mb C$. There are $\eps>0$ and $C$ such that if $V$ is $\eps$-close to $\mb C$, with $D_I(V;A_{1/2,1})\leq\delta$ and $D_Q(V;A_{1/2,1})\leq\delta'$, then $\|Q-S\|\leq C(\delta+\delta')$ for some $S\in G$.
    \item If $V_j\to Q_\#\mb C$ as varifolds in $A_{1/4,4}$ and $Q_j$ minimizes $Q'\mapsto D_{Q'}(V_j;A_{1/2,2})$, then $D_{Q_j}(V_j;A_{1/2,2})\to0$ and $Q^{-1}_{j\#}V_j\to\mb C$.
  \end{enumerate}
\end{lem}

\begin{proof}
  We begin with (i). By Lemma~\ref{lem:F}(i), for every $z\in\R^{n+1}$ we have
  \begin{equation*}
    |F(\pi_xQ^{-1}z)-F(\pi_xQ'^{-1}z)|\leq C\bigl(|Q^{-1}z|+|Q'^{-1}z|\bigr)^2\,|Q^{-1}z-Q'^{-1}z|\leq C|z|^3\,\|Q-Q'\| ,
  \end{equation*}
  and (i) follows after dividing by $|z|^3$ and taking the supremum over $\spt\|V\|\cap U$.

  We now prove (ii). Let $K=\{z\in\mb C:\ \frac58\leq|z|\leq\frac78,\ r\geq\frac14\}$. By Allard's regularity theorem, for $\eps$ small enough and every $z\in K$ there is a point $z+t\nu_{\mb C}(z)\in\spt\|V\|\cap A_{1/2,1}$ with $|t|$ as small as we like. Then $|t|\leq C\delta$ by Lemma~\ref{lem:F}(ii) and the bound on $D_I$, and so $|F(\pi_xQ^{-1}z)|\leq\delta'+C\delta$ by Lemma~\ref{lem:F}(i) and the bound on $D_Q$. It therefore suffices to find $S\in G$ with $\|Q-S\|\leq C\sup_K|F\circ\pi_x\circ Q^{-1}|$. The right hand side is continuous in $Q$, and if it vanishes then the polynomial $(|X|^2-|Z|^2)\circ Q^{-1}$ vanishes on $K$ and hence on $\mb C$, so that $Q\in G$. By compactness we may therefore assume that $Q$ is close to $G$, and write $Q=\exp(A)S$ with $S\in G$ and $A\in\mf{so}(n+1)$ small and orthogonal to the Lie algebra of $G$. For $z\in K$ the point $\exp(-A)z=z-Az+O(|A|^2)$ lies at height $-R_A(z)+O(|A|^2)$ over $\mb C$, where $R_A(z)=\langle Az,\nu_{\mb C}(z)\rangle$, and so by Lemma~\ref{lem:F}(ii),
  \begin{equation*}
    \sup_K|F\circ\pi_x\circ Q^{-1}|=\sup_K|F\circ\pi_x\circ\exp(-A)|\geq c\sup_K|R_A|-C|A|^2 .
  \end{equation*}
  If $R_A$ vanishes on $K$, then it vanishes on $\reg\mb C$ by analyticity, so that $\exp(tA)\in G$ for all $t$ and $A=0$. Thus $\sup_K|R_A|\geq c|A|$ for all such $A$. Since $A$ is small and $\|Q-S\|\leq C|A|$, this proves (ii).

  It remains to prove (iii). The minimum exists by (i), and since the supports of $V_j$ converge locally in the Hausdorff distance to $Q(\mb C)$ we have $D_{Q_j}(V_j;A_{1/2,2})\leq D_Q(V_j;A_{1/2,2})\to0$. Taking a subsequence if necessary, we may assume $Q_j\to Q'$. Every point $z\in Q(\mb C)\cap A_{1/2,2}$ is a limit of points $z_j\in\spt\|V_j\|$ with $F(\pi_xQ_j^{-1}z_j)\to0$, and so $F(\pi_xQ'^{-1}z)=0$. Thus $Q(\mb C)\subset Q'(\mb C)$, and then $Q(\mb C)=Q'(\mb C)$ by the constancy theorem. It follows that $Q^{-1}_{j\#}V_j\to\mb C$.
\end{proof}

\subsection{Normal graphs and Jacobi fields}\label{ss:jacobi}

Since $|A_\Sigma|^2=6$, the Jacobi operator of $\mb C$ is (see \cite{Simon1994CylindricalUniqueness,Szekelyhidi2023Survey})
\begin{equation*}
  L_{\mb C}u=\ptl_r^2u+\frac6r\ptl_ru+\frac1{r^2}(\Delta_\Sigma+6)u+\Delta_yu.
\end{equation*}
Dividing by the Jacobi field $r^{-2}$, we can remove the term of order zero:
\begin{equation}\label{eq:cL}
  L_{\mb C}(r^{-2}v)=r^{-2}\cL v,\qquad \cL v=\ptl_r^2v+\frac2r\ptl_rv+\frac1{r^2}\Delta_\Sigma v+\Delta_yv .
\end{equation}
Note that if $v$ is a function of $(r,y)$ alone, $\cL$ is simply the Laplacian of $\R^3\times\R^k$.

We now collect standard formulas for normal graphs over $\mb C$ and the Taylor expansion of the area for such graphs, see for instance \cite{Simon1983Asymptotics,Wang2020Deformations} and \cite[\S4]{Szekelyhidi2026Uniqueness}. 
\begin{lem}[Normal graphs]\label{lem:normal-graph}
  There are $\eps>0$ and $C$ such that the following holds. Let $W\subset\reg\mb C$ be open and let $u\in C^2(W)$ satisfy $r^{-1}|u|+|\nabla u|+r|\nabla^2u|\leq\eps$. Let $X_u(p)=p+u(p)\nu_{\mb C}(p)$.
  \begin{enumerate}[label=\textup{(\roman*)}]
    \item The unit normal $N_u$ of $\graph_{\mb C}(u)$ satisfies $|\langle X_u,N_u\circ X_u\rangle|\geq\frac12|u-\rho\,\ptl_\rho u|$.
    \item If $\graph_{\mb C}(u)$ is minimal, then
    \begin{equation*}
      |L_{\mb C}u|\leq C\bigl(r^{-3}u^2+r^{-1}|\nabla u|^2+(r^{-1}|u|+|\nabla u|)|\nabla^2u|\bigr) .
    \end{equation*}
  \end{enumerate}
\end{lem}

We next describe the two families of Jacobi fields of $\mb C$ which are homogeneous of degree one. The first is generated by the rotations of $\R^{n+1}$ and consists of the functions $R_A(z)=\langle Az,\nu_{\mb C}(z)\rangle$ for $A\in\mf{so}(n+1)$. The second consists of the functions
\begin{equation}\label{eq:UP}
  U_P=r^{-2}P(y)-\tfrac16\Delta_yP(y),
\end{equation}
where $P$ is a homogeneous cubic polynomial on $\R^k$. These are Jacobi fields by \eqref{eq:cL}, since $r^2U_P$ is a harmonic polynomial on $\R^3\times\R^k$. The  $U_P$ are precisely the nonintegrable Jacobi fields of $\mb C$.

We next recall the following computation, which shows that the fields $R_A$ and $U_P$ span the Jacobi fields of degree one which are $O(r^{-2})$ at the spine.

\begin{prop}[Degree-one Jacobi fields]\label{prop:jacobi}
  Let $U$ be a smooth solution of $L_{\mb C}U=0$ on $\reg\mb C$, homogeneous of degree one, with $\sup_{\reg\mb C\cap A_{1/2,2}}r^2|U|<\infty$. Then $U=R_A+U_P$ for some $A\in\mf{so}(n+1)$ and some homogeneous cubic polynomial $P$ on $\R^k$.
\end{prop}

\begin{proof}
  For $k=1$ this is a special case of Sz\'ekelyhidi~\cite[Lemma~2.2]{Szekelyhidi2026Uniqueness}. For general $k$, homogeneity gives $|U|\leq C\rho^3r^{-2}$, so that $\int_{\mb C\cap B_1}r^{-2}U^2\,d\cH^n<\infty$. By the expansion of Edelen--Sz\'ekelyhidi~\cite[\S2.5]{EdelenSzekelyhidi2024Liouville}, each eigenmode of $-\Delta_\Sigma$ with eigenvalue $\lambda$ is a sum of terms $r^{\gamma+2a}y^\beta\phi(\theta)$, where $-\Delta_\Sigma\phi=\lambda\phi$, $a$ is a nonnegative integer and $\beta$ is a multi-index. Homogeneity requires
  \begin{equation*}
    \gamma+2a+|\beta|=1,\qquad \gamma=-\frac52+\sqrt{\frac14+\lambda} .
  \end{equation*}
  Since the eigenvalues are $2i(i+2)+2j(j+2)$ for $i,j\geq0$, only $\lambda=0,6,12$ occur, with $\gamma=-2,0,1$, respectively. The cases $\gamma=0,1$ give precisely the rotational fields $R_A$, as in~\cite[proof of Proposition~7.1]{Szekelyhidi2026Uniqueness}. The remaining case $\gamma = 2$ has the form $r^{-2}P(y)+L(y)$, with $P$ homogeneous cubic and $L$ linear. Substitution into $L_{\mb C}U=0$ gives $6L=-\Delta_yP$, yielding $U_P$ as in~\cite[Remark~7.7]{Szekelyhidi2026Uniqueness}.
\end{proof}

\subsection{Graphs down to the scale of the leaves and non-concentration}\label{ss:blowup}

We will need the following consequence of Allard's regularity theorem \cite{Allard1972FirstVariation}, see for instance Simon \cite{Simon1993CylindricalTangentCones}, \cite[\S5]{Szekelyhidi2026Uniqueness}, \cite[Corollary~4.5]{EdelenSzekelyhidi2024Liouville}.

\begin{prop}\label{prop:graph}
  For every $B\geq1$ there are $\eps>0$ and $R_*,C\geq1$, depending only on $k$ and $B$, such that the following holds. Let $V$ be $\eps$-close to $\mb C$ and let $0<\delta\leq\eps$ with $D_I(V;A_{1/4,4})\leq B\delta$. Then there is a smooth function $u$ on $\reg\mb C\cap A_{1/3,3}\cap\{r>R_*\delta^{1/3}\}$, which we call the \emph{graph function} of $V$, such that $V$ has multiplicity one on $\graph_{\mb C}(u)$,
  \begin{equation*}
    \spt\|V\|\cap A_{2/5,5/2}\cap\{r>2R_*\delta^{1/3}\}\subset\graph_{\mb C}(u)\subset\spt\|V\|,
  \end{equation*}
  and
  \begin{equation}\label{eq:graph-bounds}
    |u|+r|\nabla u|+r^2|\nabla^2u|\leq C\delta r^{-2} .
  \end{equation}
\end{prop}

To pass from information about the graphs to close to the spine, we will need the following version of the nonconcentration estimate of \cite{EdelenSzekelyhidi2024Liouville}.

\begin{prop}[Non-concentration; {\cite[Theorem~4.4, Remark~1.2]{EdelenSzekelyhidi2024Liouville}}]\label{prop:es}
  For every $\eta\in(0,1)$ there are $C\geq1$, $\theta\in(0,1)$ and $\eps>0$, depending only on $k$ and $\eta$, such that the following holds. Let $R>0$ and $\lam\in\R$, and let $V$ be a stationary integral $n$-varifold in $B_R$ with $|\lam|+\sup_{\spt\|V\|\cap B_R}|F-\lam|\leq\eps R^3$. Then
  \begin{equation}\label{eq:es}
    \sup_{\spt\|V\|\cap B_{R/2}}|F-\lam|\leq C\sup_{\spt\|V\|\cap B_R\cap\{r\geq\theta R\}}|F-\lam|+\eta\sup_{\spt\|V\|\cap B_R}|F-\lam| .
  \end{equation}
\end{prop}

In \cite{EdelenSzekelyhidi2024Liouville} the estimate is stated slightly differently, with the first term on the right hand side of \eqref{eq:es}  expressed in terms of graphs over $T_\lam$. The form above follows from theirs by Lemma~\ref{lem:F}(ii) and \eqref{eq:leaf-expansion}. 

We will use Proposition~\ref{prop:es} in the following form.

\begin{lem}\label{lem:nonconcentration}
  Let $V_j\to\mb C$ and $\delta_j\to0$ with $\delta_j>0$ and $D_I(V_j;A_{1/4,4})\leq B\delta_j$ for some $B\geq1$, and let $u_j$ be the graph functions of $V_j$. Suppose that $\delta_j^{-1}u_j\to U_P$ in $C^2_{\mrm{loc}}(\reg\mb C\cap A_{1/3,3})$ for some homogeneous cubic polynomial $P$ on $\R^k$. Then $\delta_j^{-1}F(z_j)\to P(y_*)$ for every sequence of points $z_j\in\spt\|V_j\|$ converging to a point $(0,y_*)$ of the spine with $\frac12\leq|y_*|\leq2$. In particular, if $P=0$ then $D_I(V_j;A_{1/2,2})=o(\delta_j)$.
\end{lem}

\begin{proof}
  Let $z_j\in\spt\|V_j\|$ be such a sequence, and for simplicity write $\lam_j=\delta_jP(y_*)$. Fix $\eta\in(0,1)$, and let $C_\eta$ and $\theta$ be the constants of Proposition~\ref{prop:es} for this $\eta$. Fix also $s\in(0,\frac1{16})$ and let $B_s=B_s((0,y_*))$. Since $F$ does not depend on $y$, we may apply Proposition~\ref{prop:es} to $V_j$ on the ball $B_s$, with $\lam=\lam_j$, to obtain
  \begin{equation}\label{eq:es-applied}
    \sup_{\spt\|V_j\|\cap B_{s/2}}|F-\lam_j|\leq C_\eta\sup_{\spt\|V_j\|\cap B_s\cap\{r\geq\theta s\}}|F-\lam_j|+\eta\sup_{\spt\|V_j\|\cap B_s}|F-\lam_j| .
  \end{equation}
  We estimate the two terms on the right hand side separately.

  Let us begin with the second term, for which a crude bound suffices. Since $B_s\subset A_{1/4,4}\cap B_3$, the bound $D_I(V_j;A_{1/4,4})\leq B\delta_j$ gives $|F|\leq27B\delta_j$ on $\spt\|V_j\|\cap B_s$, and thus
  \begin{equation*}
    \sup_{\spt\|V_j\|\cap B_s}|F-\lam_j|\leq\bigl(27B+|P(y_*)|\bigr)\,\delta_j\leq C\delta_j .
  \end{equation*}
  In particular the hypothesis of Proposition~\ref{prop:es} holds for large enough $j$, which justifies \eqref{eq:es-applied}.

  The first term only involves points away from the spine, where $V_j$ is a graph. More precisely, for large enough $j$ every point of $\spt\|V_j\|\cap B_s$ with $r\geq\theta s$ is of the form $z+u_j(z)\nu_{\mb C}(z)$ for some $z=(x,y)\in\reg\mb C$ with $\frac12\theta s\leq|x|\leq2s$ and $|y-y_*|\leq2s$. At such a point, \eqref{eq:F-normal} and the convergence $\delta_j^{-1}u_j\to U_P$ give
  \begin{equation*}
    \delta_j^{-1}F=\delta_j^{-1}|x|^2u_j(z)+o(1)=|x|^2U_P(z)+o(1)=P(y)-\tfrac16|x|^2\Delta P(y)+o(1),
  \end{equation*}
  where $o(1)$ tends to zero as $j\to\infty$ with $s$ and $\eta$ fixed. Since $|y-y_*|\leq2s$ and $|x|\leq2s$, the right hand side differs from $P(y_*)$ by at most $Cs+o(1)$, and therefore
  \begin{equation*}
    \sup_{\spt\|V_j\|\cap B_s\cap\{r\geq\theta s\}}|F-\lam_j|\leq\bigl(Cs+o(1)\bigr)\,\delta_j .
  \end{equation*}

  We now insert these two bounds into \eqref{eq:es-applied} and divide by $\delta_j$. Since $z_j\to(0,y_*)$, we have $z_j\in B_{s/2}$ for large enough $j$, and so
  \begin{equation*}
    \limsup_{j\to\infty}\ \bigl|\delta_j^{-1}F(z_j)-P(y_*)\bigr|\leq C\,C_\eta\,s+C\eta,
  \end{equation*}
  where $C$ depends on neither $s$ nor $\eta$. The left hand side does not depend on $s$ or $\eta$. Letting first $s\to0$ with $\eta$ fixed, and then $\eta\to0$, we obtain $\delta_j^{-1}F(z_j)\to P(y_*)$.

  It remains to prove the last statement. Suppose that $P=0$ but that, after passing to a subsequence, there are $c>0$ and points $z_j\in\spt\|V_j\|\cap A_{1/2,2}$ with $|F(z_j)|\geq c\,\delta_j$. Since $\delta_j^{-1}u_j\to0$ locally uniformly away from the spine, Lemma~\ref{lem:F}(ii) shows that $\delta_j^{-1}F\to0$ uniformly on $\spt\|V_j\|\cap A_{1/2,2}\cap\{r\geq r_0\}$ for every $r_0>0$, and hence $r(z_j)\to0$. Passing to a further subsequence, $z_j$ converges to a point $(0,y_*)$ with $\frac12\leq|y_*|\leq2$, and then $\delta_j^{-1}F(z_j)\to0$ by the first statement, which is a contradiction.
\end{proof}

\section{The radial tilt estimate}\label{sec:tilt}

We now state the main estimate of this paper, which says that if a stationary varifold is $\delta$-close to a rotation of $\mb C$ at a given scale and the distance does not decay too much at the next scales, then the defect in the monotonicity formula is at least $c\,\delta^{4/3}$. This estimate plays the role of a \L ojasiewicz inequality as in \cite{Simon1983Asymptotics,Szekelyhidi2026Uniqueness}. 

\begin{prop}\label{prop:radial-tilt}
  For every $B\geq1$ there exist $\eps=\eps(k,B)>0$ and $c=c(k,B)>0$ such that the following holds. Let $V$ be a stationary integral $n$-varifold in an open set containing $A_{1/4,4}$ and let $Q\in O(n+1)$. Suppose that $Q^{-1}_\#V$ is $\eps$-close to $\mb C$ and that
  \begin{equation*}
    \delta:=D_Q(V;A_{1/2,2})=\min_{Q'\in O(n+1)}D_{Q'}(V;A_{1/2,2})\leq\eps,\qquad D_Q(V;A_{1/4,4})\leq B\delta .
  \end{equation*}
  Then
  \begin{equation}\label{eq:tilt-estimate}
    e(V;A_{3/5,9/10})\geq c\,\delta^{4/3} .
  \end{equation}
\end{prop}

The proof of Proposition~\ref{prop:radial-tilt} is by contradiction and blowup and will occupy the rest of this section; we refer to the discussion prior to its proof below for a sketch of the ideas.
In Lemma~\ref{lem:blowup} we recall the standard fact that a sequence of varifolds $V_j\to \mb C$ blows up to a homogeneous degree 1 Jacobi field on $\mb C$, which we may assume to be one of the $U_P$ after removing rotations.
Next, in Lemma~\ref{lem:blowup-limits} we show that the non-concentration estimate  implies that at scale $\delta_j^{1/3}$ from the spine, the varifold $V_j$ is close to the leaf $T_{\delta_jP(y)}$ over the point $y$ of the spine. Together with the second order expansion for $h_\lambda$ (\ref{eq:leaf-expansion}), we use this information to prove Proposition~\ref{prop:radial-tilt}.

\begin{lem}[Blowup]\label{lem:blowup}
  Let $B\geq1$, and let $V_j$ satisfy the hypotheses of Proposition~\ref{prop:radial-tilt} with $Q=I$, $\eps=1/j$ and $\delta=\delta_j>0$. Suppose that $e(V_j;A_{3/5,9/10})=o(\delta_j)$. Then, after passing to a subsequence, there exist $A\in\mf{so}(n+1)$ and a homogeneous cubic polynomial $P\neq0$ on $\R^k$ such that the rotated varifolds $V_j'=\exp(-\delta_jA)_\#V_j$ satisfy $D_I(V_j';A_{1/4,4})=O(\delta_j)$, and their graph functions $u_j'$ satisfy $\delta_j^{-1}u_j'\to U_P$ in $C^2_{\mrm{loc}}(\reg\mb C\cap A_{1/3,3})$.
\end{lem}

\begin{proof}
  By Allard's regularity theorem, on compact subsets of $\reg\mb C\cap A_{1/4,4}$ the varifold $V_j$ is, for large enough $j$, the multiplicity-one graph of a function $u_j\to0$ in $C^2$, and $|u_j|\leq C\delta_jr^{-2}$ by Lemma~\ref{lem:F}(ii). Combining Lemma~\ref{lem:normal-graph}(ii) with Schauder estimates and taking a subsequence if necessary, we see that $\delta_j^{-1}u_j\to U$ in $C^2_{\mrm{loc}}(\reg\mb C\cap A_{1/4,4})$, where $U$ satisfies $L_{\mb C}U=0$ and $r^2|U|\leq C$.

  We claim that $U$ is homogeneous of degree one. Indeed, for every compact $K\subset\reg\mb C\cap A_{3/5,9/10}$ and large enough $j$ the graph of $u_j$ over $K$ is contained in $A_{3/5,9/10}$, and so by Lemma~\ref{lem:normal-graph}(i) and the area formula,
  \begin{equation*}
    \int_K\bigl(u_j-\rho\,\ptl_\rho u_j\bigr)^2\,d\cH^n\leq C\,e(V_j;A_{3/5,9/10})^2=o(\delta_j^2).
  \end{equation*}
  Thus $U=\rho\,\ptl_\rho U$ on $\reg\mb C\cap A_{3/5,9/10}$, and hence on all of $\reg\mb C\cap A_{1/4,4}$ by unique continuation \cite{Aronszajn1957UniqueContinuation} since $U-\rho\,\ptl_\rho U$ is also a Jacobi field. It follows that $U$ extends to a Jacobi field on $\reg\mb C$ which is homogeneous of degree one, and by Proposition~\ref{prop:jacobi} we have $U=R_A+U_P$.

  We next remove the rotation by a standard argument (see for instance \cite{Simon1993CylindricalTangentCones,Simon1994CylindricalUniqueness}). Set $V_j'=\exp(-\delta_jA)_\#V_j$. By the rotation invariance of $D_Q$ and Lemma~\ref{lem:DQ-properties}(i) we have $D_I(V_j';A_{1/4,4})=D_{\exp(\delta_jA)}(V_j;A_{1/4,4})\leq(B+C|A|)\,\delta_j$. Moreover, since $\exp(-\delta_jA)=I-\delta_jA+O(\delta_j^2)$, the graph function of $V_j'$ is $u_j'=u_j-\delta_jR_A+O(\delta_j^2)$ in $C^2_{\mrm{loc}}$, and thus $\delta_j^{-1}u_j'\to U-R_A=U_P$.

  It remains to show that $P\neq0$, for which we use nonconcentration. If $P=0$, then Lemma~\ref{lem:nonconcentration} applied to $V_j'$ gives $D_{\exp(\delta_jA)}(V_j;A_{1/2,2})=D_I(V_j';A_{1/2,2})=o(\delta_j)$, which contradicts the minimality of $\delta_j$ for large enough $j$.
\end{proof}

We now apply the nonconcentration estimate in the form of Lemma~\ref{lem:nonconcentration} to see that the graphing functions $u_j$ converge at scale $\delta_j^{1/3}$ to an appropriate leaf of the Hardt-Simon foliation.
\begin{lem}[Convergence to the leaves]\label{lem:blowup-limits}
  Let $V_j\to\mb C$ and $\delta_j\to0$ be as in Lemma~\ref{lem:nonconcentration}, with $\delta_j^{-1}u_j\to U_P$ in $C^2_{\mrm{loc}}(\reg\mb C\cap A_{1/3,3})$, and set
  \begin{equation*}
    w_j(x,y)=\delta_j^{-1/3}\,u_j(\delta_j^{1/3}x,y),\qquad x\in C_{3,3} .
  \end{equation*}
  Then $w_j(x,y)\to h_{P(y)}(|x|)$ and $\ptl_rw_j(x,y)\to h_{P(y)}'(|x|)$, uniformly on compact subsets of $\{|x|>R_*\}\times\{\frac12\leq|y|\leq2\}$.
\end{lem}

\begin{proof}
  Since the limit is continuous, it suffices to show that $w_j(x_j,y_j)\to h_{P(y)}(|x|)$ whenever $(x_j,y_j)\to(x,y)$ with $|x|>R_*$ and $\frac12\leq|y|\leq2$. Consider the points
  \begin{equation*}
    p_j=x_j+w_j(x_j,y_j)\,\nu_{C_{3,3}}(x_j)\in\R^8,\qquad z_j=\bigl(\delta_j^{1/3}p_j,\,y_j\bigr)\in\R^{n+1} .
  \end{equation*}
  By the definition of $w_j$, the point $z_j$ is the point of $\graph_{\mb C}(u_j)$ over $(\delta_j^{1/3}x_j,y_j)$, and in particular $z_j\in\spt\|V_j\|$. Thus $p_j$ describes the graph of $u_j$ at the scale $\delta_j^{1/3}$, and we will identify the leaf of the foliation on which it lies.

  On the one hand, $p_j$ lies at height $w_j(x_j,y_j)$ over the point $x_j$ of $C_{3,3}$, and $|w_j(x_j,y_j)|\leq C|x_j|^{-2}$ by \eqref{eq:graph-bounds}. After enlarging $R_*$ if necessary, Lemma~\ref{lem:F}(ii) applies so that
  \begin{equation*}
    w_j(x_j,y_j)=h_{\lam_j}(|x_j|),\qquad\text{where }\lam_j=F(p_j) .
  \end{equation*}
  On the other hand, since $F$ is homogeneous of degree $3$ we have $\lam_j=\delta_j^{-1}F(z_j)$. Moreover $|z_j-(0,y_j)|=\delta_j^{1/3}|p_j|\leq2\delta_j^{1/3}|x_j|$, so that $z_j\to(0,y)$, and so Lemma~\ref{lem:nonconcentration} gives $\lam_j\to P(y)$. Since $h_\lam(r)$ is continuous in $(\lam,r)$, we conclude that
  \begin{equation*}
    w_j(x_j,y_j)=h_{\lam_j}(|x_j|)\to h_{P(y)}(|x|) .
  \end{equation*}

  The convergence of $\ptl_rw_j$ follows from that of $w_j$, since by \eqref{eq:graph-bounds} the second derivatives of $w_j$ in $x$ are bounded by $C|x|^{-4}$.
\end{proof}

We can now prove Proposition~\ref{prop:radial-tilt}, following the ideas sketched in the introduction.

\begin{proof}[Proof of Proposition~\ref{prop:radial-tilt}]
  The proof is by contradiction. If the proposition does not hold for some $B\geq1$, we can find a sequence of stationary integral $n$-varifolds $V_j$ and rotations $Q_j$ satisfying the hypotheses of the proposition with $\eps=1/j$ and $\delta=\delta_j$, and such that
  \begin{equation}\label{eq:small-tilt}
    e(V_j;A_{3/5,9/10})<j^{-1}\delta_j^{4/3} .
  \end{equation}
  In particular $\delta_j>0$. After rotating $V_j$, we may assume without loss of generality that $Q_j$ is the identity. Moreover, by applying Lemma~\ref{lem:blowup} and possibly replacing $V_j$, we may assume that $\delta_j^{-1}u_j\to U_P$ with $P\neq0$, where $u_j$ are the graph functions of $V_j$. For simplicity set
  \begin{equation*}
    a_j=\delta_j^{1/3},\qquad w_j(x,y)=a_j^{-1}\,u_j(a_jx,y) .
  \end{equation*}
  By Proposition~\ref{prop:graph}, for large enough $j$ the function $u_j$ is defined for $r>R_*a_j$ and $\frac35\leq\rho\leq\frac9{10}$, and satisfies \eqref{eq:graph-bounds} with $\delta=\delta_j$. Moreover, by Lemma~\ref{lem:blowup-limits} we have $w_j\to h_{P(y)}(|x|)$ and $\ptl_rw_j\to h_{P(y)}'(|x|)$, uniformly on compact subsets of $\{|x|>R_*\}\times\{\frac12\leq|y|\leq2\}$. Fix $\chi\in C^\infty_c((\frac35,\frac9{10}))$ with $\chi\geq0$ and $\chi\not\equiv0$, and for $R>R_*$ let
  \begin{equation*}
    \Omega_j=\{z\in\reg\mb C:\ r>a_jR,\ \tfrac35<\rho<\tfrac9{10}\},\qquad \Gamma_j=\{z\in\reg\mb C:\ r=a_jR,\ \tfrac35<\rho<\tfrac9{10}\} .
  \end{equation*}
  We take $R$ large enough so that Lemma~\ref{lem:normal-graph} applies to $u_j$ on $\Omega_j$.

  The key point is to consider the vector field $Y=U_P\nabla u_j-u_j\nabla U_P$ on $\Omega_j$. Since $U_P$ is a Jacobi field which is homogeneous of degree one, we have
  \begin{equation*}
    \Div Y=U_P\,L_{\mb C}u_j,\qquad \langle Y,\ptl_\rho\rangle=-\rho^{-1}\,U_P\,(u_j-\rho\,\ptl_\rho u_j) .
  \end{equation*}
  We apply the divergence theorem to $\chi(\rho)\,Y$ on $\Omega_j$. Since $\chi$ has compact support in $(\frac35,\frac9{10})$, the only boundary term is on the set $\Gamma_j$, where the outward unit normal is $-\ptl_r$. We obtain
  \begin{equation}\label{eq:green}
    \int_{\Gamma_j}\chi\,\bigl(u_j\,\ptl_rU_P-U_P\,\ptl_ru_j\bigr)\,d\cH^{n-1}=\int_{\Omega_j}\chi\,U_P\,L_{\mb C}u_j\,d\cH^n-\int_{\Omega_j}\chi'\rho^{-1}\,U_P\,(u_j-\rho\,\ptl_\rho u_j)\,d\cH^n .
  \end{equation}

  Let us begin by computing the limit of the left hand side of \eqref{eq:green}. We parametrize $\Gamma_j$ by $(\theta,y)\mapsto(a_jR\,\theta,y)$ with $\theta\in\Sigma$, so that $d\cH^{n-1}=(a_jR)^6\,d\theta\,dy$. At the point $(a_jR\,\theta,y)$ we have
  \begin{align*}
    U_P&=(a_jR)^{-2}P(y)-\tfrac16\Delta P(y), & \ptl_rU_P&=-2(a_jR)^{-3}P(y),\\
    u_j&=a_jw_j, & \ptl_ru_j&=\ptl_rw_j,
  \end{align*}
  where $w_j$ and $\ptl_rw_j$ are evaluated at $(R\theta,y)$. Therefore
  \begin{align*}
    (a_jR)^6\bigl(u_j\,\ptl_rU_P-U_P\,\ptl_ru_j\bigr)&=a_j^4\,P(y)\,\bigl(-2R^3\,w_j-R^4\,\ptl_rw_j\bigr)+\tfrac16(a_jR)^6\,\Delta P(y)\,\ptl_rw_j\\
    &=a_j^4\,P(y)\,\underbrace{\bigl(-2R^3\,w_j-R^4\,\ptl_rw_j\bigr)}_{=:\,I_j(\theta,y)}+O(a_j^6),
  \end{align*}
  where we have used that $|\ptl_rw_j|\leq CR^{-3}$ by \eqref{eq:graph-bounds}. By Lemma~\ref{lem:blowup-limits}, $I_j(\theta,y)$ converges uniformly to $W_{P(y)}(R)$, where
  \begin{equation*}
    W_\lam(R):=-2R^3h_\lam(R)-R^4h_\lam'(R)=-R^2\,\frac{d}{dR}\bigl(R^2h_\lam(R)\bigr)=b\,\lam|\lam|^{1/3}+O(\lam^2R^{-2}) .
  \end{equation*}
One can also interpret the cancellation by observing that $W_\lam$ is a weighted Wronskian of $h_\lam$ with the Jacobi field $r^{-2}$, so that the leading term $\lam r^{-2}$ in the expansion \eqref{eq:leaf-expansion} is removed. Since $a_j^4=\delta_j^{4/3}$ and $\rho\to|y|$ uniformly on $\Gamma_j$, it follows that
  \begin{equation*}
    \lim_{j\to\infty}\ \delta_j^{-4/3}\int_{\Gamma_j}\chi\,\bigl(u_j\,\ptl_rU_P-U_P\,\ptl_ru_j\bigr)\,d\cH^{n-1}=b\,\cH^6(\Sigma)\int_{\R^k}\chi(|y|)\,|P(y)|^{7/3}\,dy+O(R^{-2}) .
  \end{equation*}

  We next estimate the two terms on the right hand side of \eqref{eq:green} in terms of $ e(V;A_{3/5,9/10})$ and a smaller error, by stationarity. By Lemma~\ref{lem:normal-graph}(ii) and \eqref{eq:graph-bounds} we have $|L_{\mb C}u_j|\leq C\delta_j^2r^{-7}$ on $\Omega_j$, and $|U_P|\leq Cr^{-2}$. Thus
  \begin{equation*}
    \Bigl|\int_{\Omega_j}\chi\,U_P\,L_{\mb C}u_j\,d\cH^n\Bigr|\leq C\delta_j^2\int_{a_jR}^1r^{-9}\,r^6\,dr\leq C\delta_j^2(a_jR)^{-2}=C\delta_j^{4/3}R^{-2} .
  \end{equation*}
  For the second term, note that $|u_j|\leq C\delta_j^{1/3}R^{-2}$ on $\Omega_j$ by \eqref{eq:graph-bounds}, and so for large enough $j$ the graph of $u_j$ over $\Omega_j\cap\{\rho\in\spt\chi\}$ is contained in $A_{3/5,9/10}$.  Lemma~\ref{lem:normal-graph}(i) and the area formula then give
  \begin{equation*}
    \int_{\Omega_j\cap\{\rho\in\spt\chi\}}\bigl(u_j-\rho\,\ptl_\rho u_j\bigr)^2\,d\cH^n\leq C\,e(V_j;A_{3/5,9/10})^2 .
  \end{equation*}
By Cauchy--Schwarz and \eqref{eq:small-tilt} we obtain
  \begin{equation*}
    \Bigl|\int_{\Omega_j}\chi'\rho^{-1}\,U_P\,(u_j-\rho\,\ptl_\rho u_j)\,d\cH^n\Bigr|\leq C\,e(V_j;A_{3/5,9/10})\leq Cj^{-1}\delta_j^{4/3} .
  \end{equation*}

  Putting together these estimates, dividing \eqref{eq:green} by $\delta_j^{4/3}$ and letting $j\to\infty$, we obtain
  \begin{equation*}
    |b|\,\cH^6(\Sigma)\int_{\R^k}\chi(|y|)\,|P(y)|^{7/3}\,dy\leq CR^{-2},
  \end{equation*}
  where $C$ does not depend on $R$. Sending $R\to\infty$ we reach a contradiction, since $b\neq0$ and $P\neq0$.
\end{proof}

As a consequence of Proposition~\ref{prop:radial-tilt} we obtain Theorem~\ref{thm:isolated-intro}.

\begin{proof}[Proof of Theorem~\ref{thm:isolated-intro}]
  The proof is by contradiction. If the theorem does not hold, we can find a sequence of stationary integral $n$-cones $V_j\to\mb C$, none of which is a rotation of $\mb C$. Let $Q_j$ minimize $Q\mapsto D_Q(V_j;A_{1/2,2})$ and set $\delta_j=D_{Q_j}(V_j;A_{1/2,2})$. By Lemma~\ref{lem:DQ-properties}(iii) we have $\delta_j\to0$ and $Q^{-1}_{j\#}V_j\to\mb C$. Since $V_j$ is a cone and $F$ is homogeneous of degree $3$, we have $D_{Q_j}(V_j;A_{1/4,4})=\delta_j$ and $e(V_j;A_{3/5,9/10})=0$, and so Proposition~\ref{prop:radial-tilt} with $B=1$ gives $\delta_j=0$ for large enough $j$. Then $\spt\|V_j\|\subset Q_j(\mb C)$, and by the constancy theorem $V_j=m_j\,Q_{j\#}\mb C$ for some integer $m_j\geq1$. Since $V_j\to\mb C$ we must have $m_j=1$ for large enough $j$, which is a contradiction.
\end{proof}

\section{Proof of Theorem~\ref{thm:main}}\label{sec:uniqueness}

In this section we show how to combine Proposition~\ref{prop:radial-tilt} with the monotonicity formula to obtain uniqueness of the tangent cone  following \cite{Szekelyhidi2026Uniqueness}. Throughout this section $V$ will be a stationary integral $n$-varifold in an open set containing $\ol{B_4}$ such that some tangent cone of $V$ at $0$ is a rotation of $\mb C$ with multiplicity one. Since $\Theta(V,0)=\Theta_{\mb C}$,  by the monotonicity formula the mass excess $\cA(s)=s^{-n}\|V\|(B_s)-\ome_n\Theta_{\mb C}$ is nonnegative and nondecreasing on $(0,4]$, with
\begin{equation}\label{eq:monotonicity}
  \cA(s)-\cA(\sigma)\geq e(V;A_{\sigma,s})^2\qquad\text{for }0<\sigma<s\leq4 .
\end{equation}
For $j\geq0$ we set
\begin{equation}\label{eq:delta-j}
  \delta_j=\min_{Q\in O(n+1)}D_Q(V_{2^{-j}};A_{1/2,2})=D_{Q_j}(V_{2^{-j}};A_{1/2,2}),\qquad \bar\delta_j=\sup_{i\geq0}2^{-|i-j|}\delta_i,
\end{equation}
and
\begin{equation}\label{eq:e-j}
  \cA_j=\cA(2^{-j}),\qquad e_j=(\cA_j-\cA_{j+1})^{1/2} .
\end{equation}
The use of the envelope $\bar \delta_j$ is a small technical trick which allows us to avoid the three annulus lemma as in \cite{EdelenSzekelyhidi2024Liouville,Szekelyhidi2026Uniqueness}, although their three annulus lemma  could also be used. The scales where $\bar\delta_j$ attains its maximum, i.e. $\bar \delta_j =\delta_j$,  are precisely the scales at which Proposition~\ref{prop:radial-tilt} applies. Meanwhile at other scales the definition of $\bar \delta_j$ gives decay automatically. We will show that Proposition~\ref{prop:radial-tilt} gives summabilty of $\sum_je_j<\infty$, which implies uniqueness.

We will need a technical lemma relating the optimal rotations at adjacent scales, cf.~{\cite[Lemma~6.1]{Szekelyhidi2026Uniqueness}}
\begin{lem}\label{lem:adjacent}
  The following hold.
  \begin{enumerate}[label=\textup{(\roman*)}]
    \item We have $\delta_j\to0$ and $Q^{-1}_{j\#}V_{2^{-j}}\to\mb C$ as varifolds in $A_{1/4,4}$.
    \item We have $D_{Q_j}(V_{2^{-j}};A_{1/4,4})\leq C(\delta_{j-1}+\delta_j+\delta_{j+1})$ for all large enough $j$.
  \end{enumerate}
\end{lem}

\begin{proof}
  We begin with (i). The set of tangent cones of $V$ at $0$ is compact and connected in the varifold topology, and by Theorem~\ref{thm:isolated-intro} its subset of rotations of $\mb C$ is open. This subset is also closed since $O(n+1)$ is compact, and it is nonempty by assumption. Thus every subsequence of $V_{2^{-j}}$ has a further subsequence which converges to $Q_\#\mb C$ for some $Q\in O(n+1)$, and (i) follows from Lemma~\ref{lem:DQ-properties}(iii).

  We now prove (ii). For simplicity set $\ol V_j=Q^{-1}_{j\#}V_{2^{-j}}$ and $\tilde Q_j=Q_j^{-1}Q_{j+1}$. By the scaling and rotation invariance of $D_Q$,
  \begin{equation*}
    D_I(\ol V_j;A_{1/2,1})\leq\delta_j,\qquad D_{\tilde Q_j}(\ol V_j;A_{1/2,1})=D_{Q_{j+1}}(V_{2^{-j-1}};A_{1,2})\leq\delta_{j+1} .
  \end{equation*}
  Thus in $A_{1/2,1}$ the varifold $\ol V_j$ is close to both of the cylinders $\mb C$ and $\tilde Q_j(\mb C)$. Since $\ol V_j\to\mb C$ by (i), for large enough $j$ we may apply Lemma~\ref{lem:DQ-properties}(ii) to obtain $S_j\in G$ with
  \begin{equation}\label{eq:orbit-distance}
    \|Q_{j+1}-Q_jS_j\|=\|\tilde Q_j-S_j\|\leq C(\delta_j+\delta_{j+1}) .
  \end{equation}
  Since $Q_jS_j(\mb C)=Q_j(\mb C)$, the invariance properties of $D_Q$ and Lemma~\ref{lem:DQ-properties}(i) give
  \begin{equation*}
    D_{Q_j}(V_{2^{-j}};A_{1/4,1})=D_{Q_jS_j}(V_{2^{-j-1}};A_{1/2,2})\leq\delta_{j+1}+C\|Q_jS_j-Q_{j+1}\|\leq C(\delta_j+\delta_{j+1}) .
  \end{equation*}
  In the same way, using \eqref{eq:orbit-distance} with $j-1$ in place of $j$, we obtain $D_{Q_j}(V_{2^{-j}};A_{1,4})\leq C(\delta_{j-1}+\delta_j)$. Since $A_{1/4,4}=A_{1/4,1}\cup A_{1/2,2}\cup A_{1,4}$, this finishes the proof.
\end{proof}

Next, as in {\cite[Proposition~6.3]{Szekelyhidi2026Uniqueness}} we need an upper bound for the mass excess. 
\begin{lem}\label{lem:mass-bound}
  For every $B\geq1$ there exist $\eps=\eps(k,B)>0$ and $C=C(k,B)$ such that the following holds. Let $0<s\leq1$, $Q\in O(n+1)$ and $0\leq\delta\leq\eps$. If $Q^{-1}_\#V_s$ is $\eps$-close to $\mb C$ and $D_Q(V_s;A_{1/4,4})\leq B\delta$, then
  \begin{equation*}
    \cA(s)\leq C\delta^2 .
  \end{equation*}
\end{lem}

\begin{proof}
  Rotating $V$, we may assume that $Q$ is the identity. We may also assume $\delta>0$, since the hypotheses for $\delta=0$ imply those for every $\delta>0$. Set $f(t)=t^{-n}\|V_s\|(B_t)$ for $0<t\leq4$. By the monotonicity formula $f$ is nondecreasing, and $f(1)=\cA(s)+\Theta_{\mb C}\ome_n$. Fix $\varphi\in C^\infty_c((1,2))$ with $0\leq\varphi\leq1$ and $\varphi\not\equiv0$, and write $\varphi(z)$ for $\varphi(|z|)$. Since $df\geq0$ and $f\geq f(1)$ on $[1,2]$, the measure $d(t^nf(t))=nt^{n-1}f(t)\,dt+t^n\,df(t)$ is bounded below by $nt^{n-1}f(1)\,dt$ there, and therefore
  \begin{equation}\label{eq:mass-lower}
    \int\varphi\,d\|V_s\|=\int_1^2\varphi(t)\,d\bigl(t^nf(t)\bigr)\geq f(1)\int_1^2\varphi(t)\,nt^{n-1}\,dt=\frac{f(1)}{\Theta_{\mb C}\ome_n}\int\varphi\,d\|\mb C\| .
  \end{equation}
  We claim that
  \begin{equation}\label{eq:mass-upper}
    \int\varphi\,d\|V_s\|\leq\int\varphi\,d\|\mb C\|+C\delta^2 .
  \end{equation}
  Since $\int\varphi\,d\|\mb C\|>0$, combining \eqref{eq:mass-lower} and \eqref{eq:mass-upper} gives $f(1)\leq\Theta_{\mb C}\ome_n+C\delta^2$, which is the statement of the lemma. It therefore suffices to prove \eqref{eq:mass-upper}.

  Let us begin by estimating the contribution of the region $\{z\in B_2\setminus B_1:\ r\leq2R_*a\}$ near the spine, where $a=\delta^{1/3}$ and $R_*$ is the constant of Proposition~\ref{prop:graph}. This set is covered by at most $Ca^{-k}$ balls of radius $3R_*a$ centered at points $(0,y)$ with $\frac12\leq|y|\leq2$. By the monotonicity formula and since $V_s$ is $\eps$-close to $\mb C$, each of these balls has mass at most $Ca^n$. Since $n-k=7$, the region near the spine contributes at most $Ca^7=C\delta^{7/3}\leq C\delta^2$ to the left hand side of \eqref{eq:mass-upper}.

  By Proposition~\ref{prop:graph}, for $\eps$ small enough the rest of $\spt\|V_s\|\cap(B_2\setminus B_1)$ is contained in the graph of a function $u$, defined on a subset $W$ of $\{z\in\reg\mb C:\ r>R_*a\}$, on which $V_s$ has multiplicity one and $|u|+r|\nabla u|\leq C\delta r^{-2}$. Since the second fundamental form of $\mb C$ has trace zero and norm at most $Cr^{-1}$, the Jacobian of $X_u(z)=z+u(z)\nu_{\mb C}(z)$ is at most $1+C(r^{-2}u^2+|\nabla u|^2)$. Moreover $|X_u(z)|^2=|z|^2+u(z)^2$, so that $|\varphi(X_u(z))-\varphi(z)|\leq Cu(z)^2$. By the area formula, the remaining region therefore contributes at most
  \begin{equation*}
    \int_W\varphi\,d\cH^n+C\int_{W\cap B_3}\bigl(u^2+r^{-2}u^2+|\nabla u|^2\bigr)\,d\cH^n\leq\int\varphi\,d\|\mb C\|+C\delta^2\int_0^3r^{-6}\,r^6\,dr
  \end{equation*}
  to the left hand side of \eqref{eq:mass-upper}, which proves the claim.
\end{proof}

The following summation lemma shows the abstract mechanism yielding uniqueness of the tangent cone.
\begin{lem}\label{lem:summation}
  Let $(\cA_j)_{j\geq0}$ and $(\delta_j)_{j\geq0}$ be nonnegative sequences with $\cA_j$ nonincreasing and $\delta_j\to0$, and define $\bar\delta_j$ and $e_j$ as in \eqref{eq:delta-j} and \eqref{eq:e-j}. Suppose that there exist $c,C>0$ such that for all large enough $j$,
  \begin{equation}\label{eq:summation-hypotheses}
    \cA_j\leq C\bar\delta_j^2,\qquad\text{and}\qquad e_j\geq c\,\delta_j^{4/3}\ \text{ whenever }\bar\delta_j=\delta_j .
  \end{equation}
  Then $\sum_je_j<\infty$.
\end{lem}

\begin{proof}
  Let $j_1\geq1$ be such that \eqref{eq:summation-hypotheses} holds for $j\geq j_1$. We first claim that for $j\geq j_1$,
  \begin{equation}\label{eq:lojasiewicz-step}
    e_j\leq C\bigl(\cA_j^{1/3}-\cA_{j+1}^{1/3}\bigr)\qquad\text{whenever }e_j\geq c\,\bar\delta_j^{4/3} .
  \end{equation}
  Indeed, we may assume $e_j>0$. Then $0<\cA_j\leq C\bar\delta_j^2\leq C(e_j/c)^{3/2}$, and so by the concavity of $\tau\mapsto\tau^{1/3}$,
  \begin{equation*}
    \cA_j^{1/3}-\cA_{j+1}^{1/3}\geq\tfrac13\,\cA_j^{-2/3}(\cA_j-\cA_{j+1})=\tfrac13\,\cA_j^{-2/3}e_j^2\geq\tfrac13\,C^{-2/3}c\,e_j .
  \end{equation*}
  It follows that for every $j\geq j_1$ we have
  \begin{equation}\label{eq:e-bound}
    e_j\leq C\bigl(\cA_j^{1/3}-\cA_{j+1}^{1/3}\bigr)+c\,\bar\delta_j^{4/3} .
  \end{equation}
  Since $\cA_j$ is nonincreasing, the first term on the right hand side is nonnegative and its sum over $j$ telescopes. It therefore suffices to show that $\sum_j\bar\delta_j^{4/3}<\infty$.

  Splitting the supremum which defines $\bar\delta_j$ according to whether $i=j$, $i<j$ or $i>j$, we see that
  \begin{equation*}
    \bar\delta_j\leq\max\bigl\{\delta_j,\ \tfrac12\bar\delta_{j-1},\ \tfrac12\bar\delta_{j+1}\bigr\} .
  \end{equation*}
  Thus at every scale either $\bar\delta_j=\delta_j$, or $\bar \delta_j$ has decayed by a factor of $2$ from a neighboring scale. In the first case \eqref{eq:summation-hypotheses} gives $e_j\geq c\,\delta_j^{4/3}=c\,\bar\delta_j^{4/3}$, and so $\bar\delta_j^{4/3}\leq C(\cA_j^{1/3}-\cA_{j+1}^{1/3})$ by \eqref{eq:lojasiewicz-step}. In the second case $\bar\delta_j^{4/3}\leq2^{-4/3}(\bar\delta_{j-1}^{4/3}+\bar\delta_{j+1}^{4/3})$. Hence for every $j\geq j_1$ we have
  \begin{equation*}
    \bar\delta_j^{4/3}\leq C\bigl(\cA_j^{1/3}-\cA_{j+1}^{1/3}\bigr)+2^{-4/3}\bigl(\bar\delta_{j-1}^{4/3}+\bar\delta_{j+1}^{4/3}\bigr) .
  \end{equation*}
  We sum this over $j_1\leq j\leq N$. The sums of $\bar\delta_{j-1}^{4/3}$ and of $\bar\delta_{j+1}^{4/3}$ over this range are each at most $\sum_{j=j_1}^N\bar\delta_j^{4/3}$ plus one further term, namely $\bar\delta_{j_1-1}^{4/3}$ and $\bar\delta_{N+1}^{4/3}$ respectively. Since $2\cdot2^{-4/3}=2^{-1/3}$, we thus obtain
  \begin{equation*}
    \sum_{j=j_1}^N\bar\delta_j^{4/3}\leq C\,\cA_{j_1}^{1/3}+2^{-1/3}\sum_{j=j_1}^N\bar\delta_j^{4/3}+\bar\delta_{j_1-1}^{4/3}+\bar\delta_{N+1}^{4/3} .
  \end{equation*}
  Since $2^{-1/3}<1$ and the sum is finite, we may subtract the second term on the right hand side from both sides. Recalling that $\bar\delta_j\leq\sup_i\delta_i$ for every $j$, we arrive at
  \begin{equation*}
    \sum_{j=j_1}^N\bar\delta_j^{4/3}\leq C\,\cA_{j_1}^{1/3}+C\sup_i\delta_i^{4/3},
  \end{equation*}
  where $C$ does not depend on $N$. Letting $N\to\infty$ and recalling \eqref{eq:e-bound}, this finishes the proof.
\end{proof}

We may now finish the proof of Theorem~\ref{thm:main}.

\begin{proof}[Proof of Theorem~\ref{thm:main}]
  By Lemma~\ref{lem:adjacent} we have $\delta_j\to0$, hence also $\bar\delta_j\to0$, and $Q^{-1}_{j\#}V_{2^{-j}}\to\mb C$. Moreover, since $\delta_j\leq\bar\delta_j$ and $\delta_{j\pm1}\leq2\bar\delta_j$, for large enough $j$ we have
  \begin{equation}\label{eq:window}
    D_{Q_j}(V_{2^{-j}};A_{1/4,4})\leq C(\delta_{j-1}+\delta_j+\delta_{j+1})\leq B\,\bar\delta_j
  \end{equation}
  for a constant $B=B(k)$. We may therefore apply Lemma~\ref{lem:mass-bound} with $s=2^{-j}$, $Q=Q_j$ and $\delta=\bar\delta_j$ to obtain $\cA_j\leq C\bar\delta_j^2$ for large enough $j$. If moreover $\bar\delta_j=\delta_j$, then \eqref{eq:window} is the last hypothesis of Proposition~\ref{prop:radial-tilt}, and so by \eqref{eq:monotonicity},
  \begin{equation*}
    e_j\geq e(V_{2^{-j}};A_{3/5,9/10})\geq c\,\delta_j^{4/3} .
  \end{equation*}
  Thus \eqref{eq:summation-hypotheses} holds for all large enough $j$, and Lemma~\ref{lem:summation} gives $\sum_je_j<\infty$. It is standard that this summability over dyadic scales implies that the tangent cone of $V$ at $0$ is unique, see for instance \cite{AllardAlmgren1981Radial,Simon1983Asymptotics}. This finishes the proof.
\end{proof}

\bibliographystyle{alphaurl}
\bibliography{bibliography}

\end{document}